\documentclass[11pt,a4paper]{amsart}

\usepackage{iftex}
\ifpTeX
\PassOptionsToPackage{dvipdfmx}{geometry}
\PassOptionsToPackage{dvipdfmx}{graphicx}
\PassOptionsToPackage{dvipdfmx}{xcolor}
\PassOptionsToPackage{dvipdfmx}{hyperref}
\fi

\usepackage[utf8]{inputenc}
\usepackage[english]{babel}

\usepackage[
truedimen,
left=25truemm,right=25truemm,
top=30truemm,bottom=30truemm
]{geometry}

\usepackage{amsmath,amsthm,amssymb,amsfonts}
\usepackage{mathtools}

\usepackage{graphicx}
\usepackage{subcaption}
\usepackage{float}
\usepackage{setspace}
\usepackage{enumitem}
\usepackage{framed}
\usepackage[dvipsnames]{xcolor}
\usepackage[all]{xy}
\usepackage{mathrsfs}
\usepackage{listings}
\usepackage{url}

\usepackage{tikz}
\usetikzlibrary{trees}

\usepackage{hyperref}
\usepackage{cleveref}

\setlist[enumerate,1]{
itemsep=2pt,
label=(\arabic*),
ref=\arabic*,
font=\upshape,
leftmargin=\dimexpr\leftmargini-8pt\relax,
labelsep=5pt
}

\makeatletter
\renewcommand{\p@subfigure}{}
\makeatother

\crefformat{subfigure}{figure~#2#1#3}
\Crefformat{subfigure}{Figure~#2#1#3}

\theoremstyle{plain}
\newtheorem{thm}{\textrm{Theorem}}[section]
\newtheorem{lem}[thm]{\textrm{Lemma}}

\newtheorem{prop}[thm]{\textrm{Proposition}}

\theoremstyle{definition}
\newtheorem{example}[thm]{\textrm{Example}}
\newtheorem{defi}[thm]{\textrm{Definition}}
\newtheorem{rem}[thm]{\textrm{Remark}}

\crefname{thm}{theorem}{theorems}
\Crefname{thm}{Theorem}{Theorems}
\crefname{lem}{lemma}{lemmas}
\Crefname{lem}{Lemma}{Lemmas}
\crefname{cor}{corollary}{corollaries}
\Crefname{cor}{Corollary}{Corollaries}
\crefname{prop}{proposition}{propositions}
\Crefname{prop}{Proposition}{Propositions}
\crefname{example}{example}{examples}
\Crefname{example}{Example}{Examples}
\crefname{defi}{definition}{definitions}
\Crefname{defi}{Definition}{Definitions}
\crefname{rem}{remark}{remarks}
\Crefname{rem}{Remark}{Remarks}

\AddToHook{env/lem/begin}{\crefalias{thm}{lem}}
\AddToHook{env/cor/begin}{\crefalias{thm}{cor}}
\AddToHook{env/prop/begin}{\crefalias{thm}{prop}}
\AddToHook{env/example/begin}{\crefalias{thm}{example}}
\AddToHook{env/defi/begin}{\crefalias{thm}{defi}}
\AddToHook{env/rem/begin}{\crefalias{thm}{rem}}

\DeclareMathOperator{\Int}{Int}
\DeclareMathOperator{\im}{Im}
\DeclareMathOperator{\id}{id}
\DeclareMathOperator{\Diff}{Diff}
\DeclareMathOperator{\var}{Var}
\DeclareMathOperator{\coker}{Coker}

\title{Lefschetz fibrations from $5$-manifolds to $3$-manifolds}
\author[K. Iwakura]{Koki Iwakura}
\address{Joint Graduate School of Mathematics for Innovation, Kyushu University, Motooka 744, Nishiku, Fukuoka 819-0395, Japan.}
\email{iwakura.kouki.285@s.kyushu-u.ac.jp}

\begin{document}

\begin{abstract}
We study Lefschetz fibrations from $5$-manifolds to $3$-manifolds in the sense of Zuddas.
We prove that a closed, oriented, simply connected $5$-manifold admits a Lefschetz fibration to $S^3$ if and only if it admits a spin$^c$ structure. 
We also show that such a $5$-manifold admits an allowable genus-$1$ Lefschetz fibration to $S^3$ if and only if it admits a spin structure. 
Moreover, we realize every finitely presented group as the fundamental group of a source manifold.  
Furthermore, we give a necessary condition for a Lefschetz fibration to admit a section and construct examples of Lefschetz fibrations that admit no section.
\end{abstract}

\maketitle

\section{Introduction}
The work of Donaldson~\cite{Don} and Gompf~\cite{GS} established a connection between symplectic structures on $4$-manifolds and Lefschetz pencils and fibrations.
This naturally leads us to ask whether we can use smooth maps to characterize the existence of other structures on manifolds.
In this paper, we focus on Lefschetz fibrations from $5$-manifolds to $3$-manifolds in the sense of Zuddas~\cite{Zud}.
Our main theorem characterizes the existence of spin$^c$ and spin structures on closed, oriented, simply connected $5$-manifolds in terms of such fibrations.

\begin{thm}\label{Thm1.1}
Let $X$ be a closed, oriented, simply connected $5$-manifold.
Then, $X$ admits a spin$^c$ structure if and only if it admits a Lefschetz fibration to $S^3$.
Moreover, $X$ admits a spin structure if and only if it admits an allowable genus-$1$ Lefschetz fibration to $S^3$.
\end{thm}

We outline the proof of \Cref{Thm1.1}.
In \Cref{Prop3.1}, we prove that if a closed, oriented $5$-manifold $X$ admits a Lefschetz fibration to a closed, oriented $3$-manifold, then $X$ admits a spin$^c$ structure.
This claim does not require $X$ to be simply connected.
In \Cref{Prop3.3}, we use Barden's classification~\cite{Bar} of simply connected $5$-manifolds to construct a Lefschetz fibration from $X$ to $S^3$ when $X$ is simply connected and admits a spin$^c$ structure.
When $X$ is spin, our construction yields an allowable genus-$1$ Lefschetz fibration to $S^3$.
Conversely, suppose that $X$ admits such a fibration.
We choose an open book of $S^3$ with a disk as the page.
By Skora’s result~\cite{Sko}, we may assume that the critical value set is a closed braid with respect to this open book.
Then, the Lefschetz fibration induces an open book on the source manifold $X$ and restricts on each page to an allowable genus-$1$ Lefschetz fibration over a disk.
We use Stipsicz's spin criterion~\cite{Sti} to show that each page is spin and then deduce that $X$ is spin.
It follows from a theorem of Geiges~\cite{Gei} that a closed, oriented, simply connected $5$-manifold admits a spin$^c$ structure if and only if it admits a contact structure.
Thus, by \Cref{Thm1.1}, such a manifold admits a Lefschetz fibration to $S^3$ if and only if it admits a contact structure.

Finally, we discuss fundamental groups and sections.
In \cite{ABKP, Kor}, it is shown that every finitely presented group can be realized as the fundamental group of the total space of a Lefschetz fibration over $S^2$.
Using a result of Korkmaz~\cite{Kor}, we construct a Lefschetz fibration from a closed, oriented $5$-manifold $X$ to $S^3$ such that the fundamental group of $X$ is isomorphic to a prescribed finitely presented group.
This means that there are infinitely many Lefschetz fibrations to $S^3$ whose source manifolds are not simply connected.

Baykur and Hamada~\cite{BH} constructed infinitely many Lefschetz fibrations over $S^2$ that admit no section.
In \Cref{prop3.13}, we show that if a Lefschetz fibration from a closed, oriented $5$-manifold $X$ to $S^3$ admits a section, then $H_2(X;\mathbb{Z})$ is infinite.
Barden's classification includes infinitely many pairwise non-diffeomorphic closed, simply connected, spin $5$-manifolds with finite second homology.
By \Cref{Thm1.1}, each such manifold admits a Lefschetz fibration to $S^3$.
By \Cref{prop3.13}, no such fibration admits a section.

\subsection*{Contents}
In Section~2, we introduce the necessary notation.
In Section~3, we prove the spin$^c$ and spin criteria in \Cref{Thm1.1}.
In Section~4, we discuss fundamental groups and sections.

\subsection*{Notation}
In this paper, unless otherwise specified, manifolds and maps between them are assumed to be of class $C^ {\infty}$.
The orientation of a manifold with boundary induces an orientation on its boundary by the outward-first convention.
For an oriented manifold $W$ with boundary, $\Diff_\partial(W)$ denotes the group of orientation-preserving diffeomorphisms of $W$ that fix $\partial W$ pointwise. 
We write $\mathrm{Mod}(W,\partial W)$ for the mapping class group of $W$ relative to the boundary.

\subsection*{Acknowledgement}
The author thanks Osamu Saeki, Noriyuki Hamada, Rustam Sadykov, and Takahiro Oba for fruitful discussions. 
Furthermore, the author also thanks R.~\.{I}nan\c{c} Baykur for his suggestion concerning  the spin criterion and for his comments. 
This work was supported by the WISE program (MEXT) at Kyushu University and by JSPS KAKENHI Grant Number JP26KJ1778.

\subsection*{AI use}
The author mainly used ChatGPT (OpenAI) to help check computations and logical arguments, improve the writing, and construct the examples of Lefschetz fibrations in \Cref{Prop3.3}.
The author takes full responsibility for the content of this paper.

\section{Preliminaries}
We recall some notions used to state and prove \Cref{Thm1.1}.
In what follows, we call a point at which the differential is not surjective a \emph{critical point}. 
Otherwise, it is called a \emph{regular point}.
The image of a critical point is called a \emph{critical value}, and every other value in the target is called a \emph{regular value}.
The set of all critical points of a map $f$ is denoted by $C_f$ and is called the \emph{critical point set} of $f$. 
The set $f(C_f)$ is called the \emph{critical value set} of $f$.

In this section, let $X$ be a closed, oriented $5$-manifold, $Y$ be a compact, oriented $4$-manifold possibly with boundary, $M$ be a closed, oriented $3$-manifold, and $N$ be a compact, oriented surface possibly with boundary.

\subsection{Lefschetz fibrations from $4$-manifolds to surfaces}
We briefly recall some basic notions related to Lefschetz fibrations from $4$-manifolds to surfaces.
For more details, see \cite{GS}.

\begin{defi}
A map $g\colon Y\to N$ is called a \emph{Lefschetz fibration} if the following conditions hold: 
\begin{enumerate}
\item $g^{-1}(\partial N)=\partial Y$.
\item For each $p\in C_g$, there exist local coordinates $(z_1,z_2)$ in $Y$ centered at $p$ and $w$ in $N$ centered at $g(p)$ that are compatible with the orientations such that $g$ is given by
$$
g: \mathbb{C}^2\to\mathbb{C}; \hspace{1pt}
(z_1,z_2)\mapsto w=z_1^2+z_2^2. 
$$
\item The restriction $g|_{C_g}\colon C_g\to\Int N$ is injective.
\end{enumerate}
\end{defi}

For each critical value of $g$, we take a sufficiently small disk $D$ centered at that value and containing no other critical values.
We choose a base point on $\partial D$.
The monodromy of the surface bundle $g|_{g^{-1}(\partial D)}\colon g^{-1}(\partial D)\to \partial D$ is a Dehn twist along a simple closed curve in the fiber over the base point.
We say that $g$ is \emph{allowable} if each such curve is homologically essential in the corresponding fiber.

\subsection{Lefschetz fibrations from $5$-manifolds to $3$-manifolds}
We next recall the definition of a Lefschetz fibration from a $5$-manifold to a $3$-manifold. 
For more details, see \cite{Zud}.

\begin{defi}
A map $f\colon X\to M$ is called a \emph{Lefschetz fibration} if the following conditions hold: 
\begin{enumerate}
\item For each $p\in C_f$, there exist local coordinates $(x,z_1,z_2)$ in $X$ centered at $p$ and $(y,w)$ in $M$ centered at $f(p)$ that are compatible with the orientations such that $f$ is written as
$$
f: \mathbb{R}\times\mathbb{C}^2\to\mathbb{R}\times\mathbb{C}; \hspace{1pt}
(x,z_1,z_2)\mapsto (y,w)=(x, z_1^2+z_2^2). 
$$
\item The restriction $f|_{C_f}\colon C_f\to M$ is injective. 
\end{enumerate}
\end{defi}

The critical value set $f(C_f)$ is a $1$-dimensional submanifold of $M$, that is, a link in $M$.
For each critical value of $f$, we take a sufficiently small disk $D$ centered at that value and intersecting $f(C_f)$ transversely only at its center.
The restriction $f|_{f^{-1}(\partial D)}\colon f^{-1}(\partial D)\to \partial D$ is a surface bundle with (right or left-handed) Dehn twist along a simple closed curve as the monodromy. 
We say that $f$ is \emph{allowable} if every such curve is homologically essential. 
Note that the Dehn twists corresponding to any two points on the same component of $f(C_f)$ are conjugate up to inversion after identifying the regular fibers.
Since diffeomorphisms preserve homological essentiality, it suffices to consider one point on each component of $f(C_f)$ to verify that $f$ is allowable.

The next example shows how we can construct a Lefschetz fibration from a $5$-manifold to $S^3$ using a Lefschetz fibration from a $4$-manifold to a disk together with a compatible pair of diffeomorphisms of the source and target manifolds.

\begin{example}\label{Example2.3}
Let $g\colon Y\to D^2$ be a Lefschetz fibration of a compact, oriented $4$-manifold $Y$ with boundary. 
Suppose that $h\in\Diff_{\partial}(Y)$ and $\rho\in\Diff_{\partial}(D^2)$ make the following diagram commute, and that $\rho$ preserves $g(C_g)$ setwise.
$$
\xymatrix{
Y\ar[r]^{h}\ar[d]_{g} & Y\ar[d]^{g} \\
D^2\ar[r]_{\rho} & D^2. 
}
$$
By isotopies fixing the boundaries, we may assume that $h$ and $\rho$ are the identity near their boundaries, and the diagram still commutes. 
Then, we define $X=(Y\times_{h} S^1)\cup(\partial Y\times D^2)$ and set $S^3=(D^2\times_{\rho} S^1)\cup(S^1\times D^2)$, where $Y\times_{h} S^1$ and $D^2\times_{\rho} S^1$ are the mapping tori of $h$ and $\rho$, respectively. 
Then, we define a map $f\colon X\to S^3$ by
$$
f(x)=
\begin{cases}
[g(y), t]\in D^2\times_{\rho} S^1, &  (x=[y,t]\in\text{$Y\times_h S^1$}), \\ 
(g(y), z)\in S^1\times D^2, & (x=(y,z)\in\text{$\partial Y\times D^2$}),  
\end{cases}
$$
which is a Lefschetz fibration. 
Moreover, the critical value set $f(C_f)\subset S^3$ is the closure of the braid represented by $\rho$. 
\end{example}

\subsection{Matching paths, matching spheres}
Let $g\colon Y\to D^2$ be a Lefschetz fibration. 
Following \cite{Sei}, we define matching paths and matching spheres.

\begin{defi}
A simple arc $\gamma\colon [-1,1]\to\Int D^2$ is called a \emph{matching path} for $g$ if the following conditions hold:
\begin{enumerate}
\item $\gamma^{-1}(g(C_g))=\{-1,1\}$, 
\item The vanishing cycles in $g^{-1}(\gamma(0))$ associated with $\gamma|_{[-1,0]}$ and $\gamma|_{[0,1]}$ are isotopic. 
\end{enumerate}
After an isotopy making their boundaries coincide, we glue two thimbles corresponding to $\gamma|_{[-1,0]}$ and $\gamma|_{[0,1]}$ along their common boundary. 
The resulting embedded sphere in $Y$ is called a \emph{matching sphere} for $\gamma$; see \Cref{Fig1}.  
\begin{figure}
    \centering
    \includegraphics[width=0.5\linewidth]{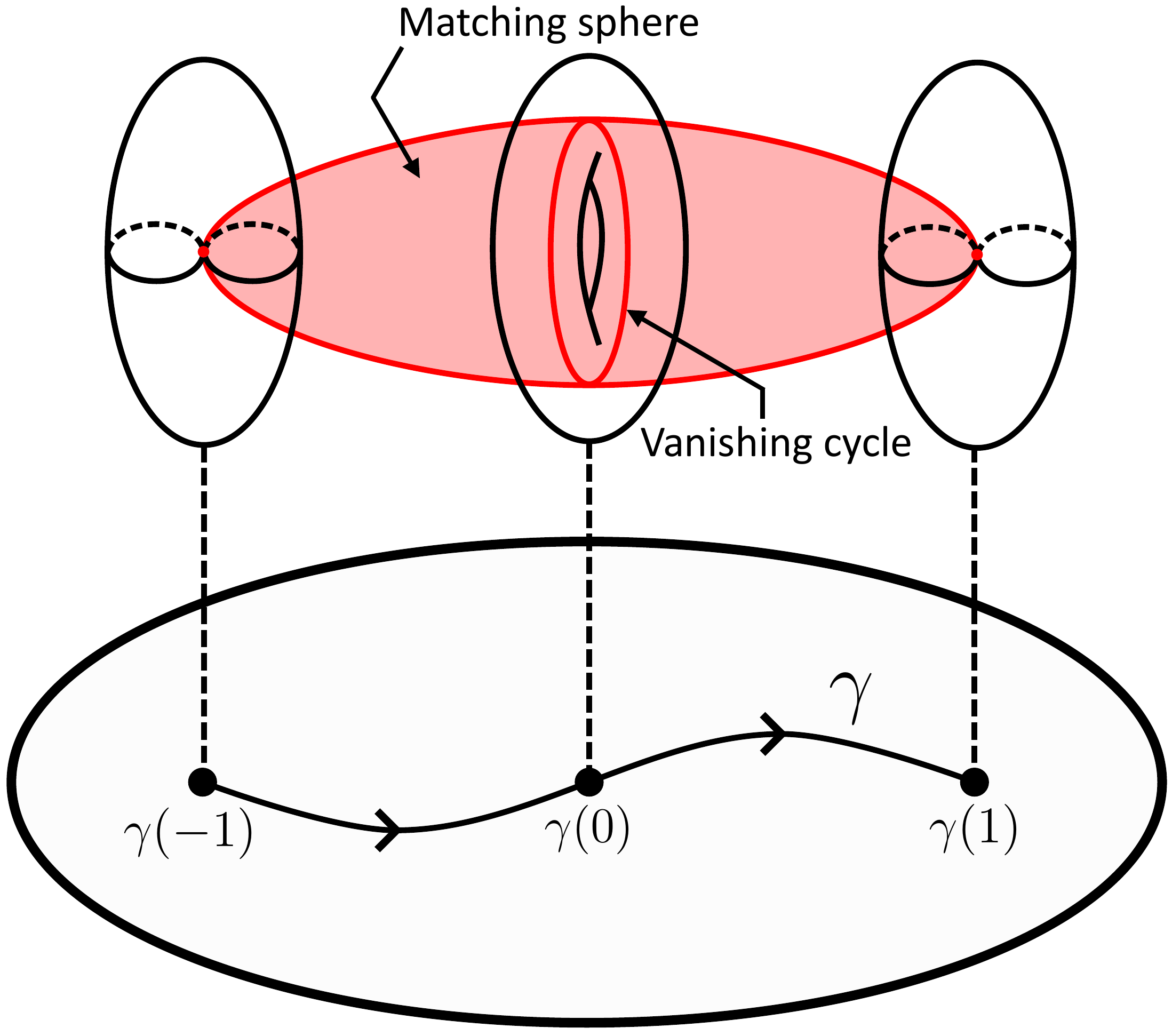}
    \caption{A matching path $\gamma$ and a matching sphere.}
    \label{Fig1}
\end{figure}
\end{defi}

\subsection{Dehn twists}
Following \cite{Don2}, we recall the Dehn twist along a sphere.
Identify $TS^2$ with
$$
TS^2=\{(x,v)\in\mathbb{R}^3\times\mathbb{R}^3\mid |x|=1, x\cdot v=0\}, 
$$
where $x\cdot v$ denotes the Euclidean inner product of $x$ and $v$. 
For $v\neq 0$ and $\lambda\in\mathbb{R}$, let $R_\lambda$ denote rotation through angle $\lambda$ in the plane spanned by $x$ and $v$, where positive rotation turns $x$ toward $v$.
Let $\Lambda\colon [0,\infty)\to\mathbb{R}$ be a smooth function such that $\Lambda(t)=0$ for all sufficiently small $t$ and $\Lambda(t)=\pi$ for all sufficiently large $t$. 
Define a map $\widetilde{R}\colon TS^2\to TS^2$ by 
$$
\widetilde{R}(x,v)=
\begin{cases}
R_{\Lambda(|v|)}(-x,-v), & (v\neq 0),\\
(-x,0), & (v=0), 
\end{cases}
$$
which is a diffeomorphism.

Let $\Sigma\subset\Int Y$ be an embedded sphere with $[\Sigma]\cdot[\Sigma]=-2$, where ``$\cdot$" denotes the intersection form of $Y$. 
Then, the tubular neighborhood of $\Sigma$ is identified with $DTS^2$. 
Identifying $TS^2$ with $\Int DTS^2$, we define the Dehn twist along $\Sigma$ as follows.

\begin{defi}
The \emph{Dehn twist} $T_\Sigma\in\Diff_{\partial}(Y)$ along $\Sigma$ is given by $\widetilde{R}$ on the interior of the tubular neighborhood of $\Sigma$ and by the identity elsewhere. 
\end{defi}

Since $T_\Sigma$ is the antipodal map on $\Sigma$ and the identity outside of the tubular neighborhood of $\Sigma$, the isomorphism ${T_\Sigma}_*\colon H_2(Y;\mathbb{Z})\to H_2(Y;\mathbb{Z})$ is written as 
$$
{T_\Sigma}_*(z)=z+(z\cdot [\Sigma])[\Sigma]. 
$$

\subsection{Lattice}
We recall some terminology and notation for lattices.
We refer to \cite{Dol, Huy}. 
A \emph{lattices} of rank $r$ is a free $\mathbb{Z}$-module $L$ of rank $r$ equipped with a symmetric bilinear form $Q\colon L\times L\to\mathbb{Z}$. 
We allow $Q$ to be degenerate and write $Q(x,y)=x\cdot y$. 
For lattices $L_1$ and $L_2$, a homomorphism $\phi\colon L_1\to L_2$ of modules is a \emph{homomorphism} (of lattices) if $\phi(x)\cdot\phi(y)=x\cdot y$ for all $x,y\in L_1$. 
A bijective homomorphism is called an \emph{isometry}.
If there exists an isometry between $L_1$ and $L_2$, we say that $L_1$ and $L_2$ are \emph{isomorphic} and write $L_1\cong L_2$. 
The group of isometries of $L$ is called the \emph{orthogonal group} of $L$ and is denoted by $O(L)$.

Let $L'$ and $L$ be lattices with bilinear forms $Q'$ and $Q$, respectively. 
We call $L'$ a \emph{sublattice} of $L$ if $L'$ is a submodule of $L$ and $Q'=Q|_{L'\times L'}$. 
For $m\in\mathbb{Z}$, we denote by $L(m)$ the lattice obtained from $L$ by replacing $Q$ with $m Q$.

Let $L_1$ and $L_2$ be lattices with bilinear forms $Q_1$ and $Q_2$, respectively. 
The \emph{orthogonal sum} $L_1\perp L_2$ is the direct sum $L_1\oplus L_2$ equipped with the bilinear form $Q_1\oplus Q_2$ given by 
$$
(Q_1\oplus Q_2)((x_1,y_1),(x_2,y_2))=Q_1(x_1,x_2)+Q_2(y_1,y_2). 
$$ 
We denote the orthogonal sum of $k$ copies of $L$ by $L^{\perp k}$.

Let $b_1,\dots, b_r$ be a basis of the underlying module of $L$.
The matrix $Q_L=(b_i\cdot b_j)_{1\leq i,j\leq r}$ is called the \emph{Gram matrix} of $L$ with respect to this basis. 
Let $L_1$ and $L_2$ be lattices of rank $r$, and let $Q_{L_1}$ and $Q_{L_2}$ be their Gram matrices with respect to chosen bases. 
Then, $L_1\cong L_2$ if and only if there exists $T\in GL_r(\mathbb{Z})$ such that $Q_{L_1}=T^t Q_{L_2} T$.

We finally recall some examples of lattices used in this paper.

\begin{example}
\begin{enumerate}[labelindent=0pt, leftmargin=*]
\item The lattice $A_r$ for $r\geq 1$ is defined according to the Dynkin diagram $A_r$ shown in \Cref{Fig1_1}.
This lattice is defined as $\mathbb{Z}^r$ equipped with $Q(x,y)=x^t G y$,
where $G=(G_{ij})_{1\leq i,j\leq r}$ is given by
$$
G_{ij}=
\begin{cases}
2,  & (i=j),\\
-1, & (\text{vertices } i \text{ and } j \text{ are adjacent}),\\
0,  & (\text{otherwise}).
\end{cases}
$$
\item The lattice $E_8$ has rank $8$. Its Gram matrix is defined
by the same rule as in (1), using the Dynkin diagram of type $E_8$
shown in \Cref{Fig1_2}.
\item The lattice $U$ is of rank $2$ and the Gram matrix is
$$
\begin{pmatrix}
0 & 1 \\
1 & 0
\end{pmatrix}.
$$
This lattice is called the \emph{hyperbolic plane}.
\begin{figure}
\centering
\begin{subfigure}[t]{0.27\linewidth}
\centering
\raisebox{-0.4\height}{%
\includegraphics[width=\linewidth]{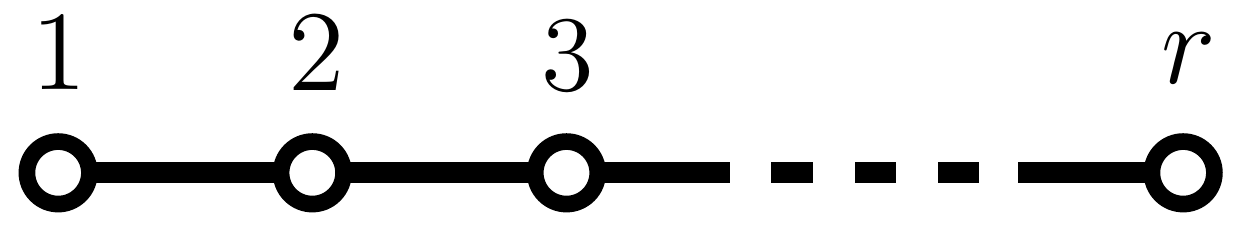}%
}
\caption{Type $A_r$}
\label{Fig1_1}
\end{subfigure}
\hspace{30pt}
\begin{subfigure}[t]{0.32\linewidth}
\centering
\raisebox{-0.5\height}{%
\includegraphics[width=\linewidth]{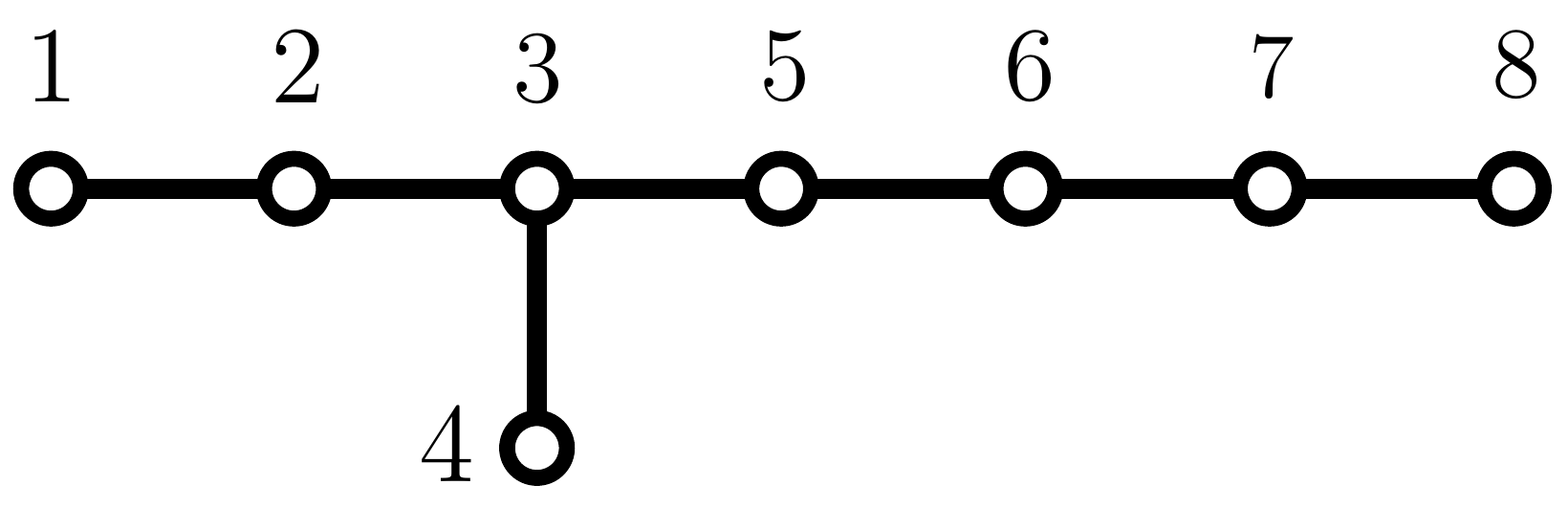}%
}
\caption{Type $E_8$}
\label{Fig1_2}
\end{subfigure}
\caption{Dynkin diagrams}
\label{Fig2}
\end{figure}
\end{enumerate}
Note that the lattices $A_r(-1)$ and $E_8(-1)$ are defined by replacing each $G_{ij}$ with $-G_{ij}$.
\end{example}

\subsection{Open books}
Following~\cite{Sae,NMS}, we recall the definition of an open book.
In our applications, $W$ and its page $P$ are $X$ and $Y$, or $M$ and $N$, respectively.

\begin{defi}
Let $B$ be a closed $n$-manifold embedded with trivial normal bundle in a closed, connected, oriented $(n+2)$-manifold $W$, where $n\geq 1$.
Let $N(B)$ be a tubular neighborhood of $B$ in $W$.
Assume that there exist a fiber bundle $\pi\colon W\setminus B\to S^1$ and a trivialization $\phi\colon B\times D^2\to N(B)$ that make the following diagram commute
$$
\xymatrix@C=1em@R=1.7em{
B\times(D^2\setminus\{0\})\ar[rr]^(0.55){\phi}\ar[dr]_{A}
& & N(B)\setminus B \ar[dl]^(0.5){\pi} \\
& S^1, &
}
$$
where $A\colon B\times(D^2\setminus\{0\})\to S^1$ is the map given by $(x,z)\mapsto z/|z|$ and $D^2=\{z\in\mathbb{C}\mid |z|\leq 1\}$.
Then, we call $(B,\pi)$ an \emph{open book} on $W$.
Here, $B$ is called the \emph{binding}, $\pi$ is called the \emph{projection}, and $\overline{\pi^{-1}(\theta)}$ is called a \emph{page} for each $\theta\in S^1$.
\end{defi}

Let $P$ be a compact, connected, oriented $(n+1)$-manifold with boundary $B$, and let $h\colon P\to P$ be an orientation-preserving diffeomorphism with $h|_{\partial P}=\id$.
We also call the pair $(P,h)$ an \emph{open book}.
The mapping torus $P\times_{h}S^1$ is obtained from $P\times[0,1]$ by identifying $(x,1)$ with $(h(x),0)$.
Set $W=(P\times_{h}S^1)\cup_{B\times S^1}(B\times D^2)$.
Define a map $\pi\colon P\times_{h}S^1\to S^1$ by $[x,t]\mapsto e^{2\pi i t}$. 
Extending $\pi$ by $A$ on $B\times(D^2\setminus\{0\})$, we obtain a map $\pi\colon W\setminus(B\times\{0\})\to S^1$.
Then $(B\times\{0\},\pi)$ is an open book on $W$.
Conversely, an open book $(B,\pi)$ on $W$ gives a pair $(P,h)$, where $P$ is a page and $h$ represents the monodromy of $(B,\pi)$ relative to $\partial P$.
For more details, see~\cite{NMS}.

\subsection{Variation map}
The \emph{variation map} $\var(h)\colon H_2(Y,\partial Y;\mathbb{Z})\to H_2(Y;\mathbb{Z})$ associated with $h\in\Diff_{\partial}(Y)$ is defined by
$$
\var(h)(x)=[h_{\sharp}(\zeta)-\zeta], 
$$
where $\zeta\in C_2(Y)$ represents $x\in H_2(Y,\partial Y;\mathbb{Z})$ and $h_\sharp\colon C_2(Y)\to C_2(Y)$ is the induced chain map. 
Since $h$ is the identity on $\partial Y$, the variation map is well-defined. 
See \cite{Ste} for more details.

For our purpose, we now assume that $Y$ is simply connected. 
By Poincar\'e duality and the universal coefficient theorem, we have $H_2(Y,\partial Y;\mathbb{Z})\cong\mathrm{Hom}(H_2(Y;\mathbb{Z}),\mathbb{Z})$. 
We also write $x\cdot y$ for the value of the natural pairing $H_2(Y,\partial Y;\mathbb{Z})\times H_2(Y;\mathbb{Z})\to\mathbb{Z}$ on $(x,y)$.

\begin{lem}\label{Lem2.7}
We have the following formulas: 
\begin{enumerate}
\item $\var(T_\Sigma)(x)=(x\cdot [\Sigma])[\Sigma]$. 
\item $\var(h_1\circ h_2)=\var(h_1)\circ {h_2}_*+\var(h_2)$. 
\end{enumerate}
Here, $\Sigma\subset\Int Y$ is an embedded sphere with $[\Sigma]\cdot[\Sigma]=-2$  and $h_1,h_2\in\Diff_{\partial}(Y)$.
\end{lem}

\begin{proof}
The first statement follows from the definition of $T_\Sigma$.  
The equation
$$
(h_1\circ h_2)_\sharp(\zeta)-\zeta=({h_1}_\sharp-\id)\circ {h_2}_\sharp(\zeta)+({h_2}_\sharp-\id)(\zeta)
$$
gives the second formula. 
\end{proof}

We next give formulas in terms of the bases of $H_2(Y;\mathbb{Z})$ and $H_2(Y,\partial Y;\mathbb{Z})$. 
Since $Y$ is simply connected, $H_2(Y;\mathbb{Z})$ is torsion free. 
Then, we regard $H_2(Y;\mathbb{Z})$ as a lattice with the intersection form as the bilinear form. 
Let $b_1,\dots,b_{r}$ be a basis of $H_2(Y;\mathbb{Z})$. 
We denote by $b^*_1,\dots,b^*_{r}$ the basis of $H_2(Y,\partial Y;\mathbb{Z})$ characterized by $b_i^*\cdot b_j=\delta_{ij}$. 
Let $V_h$ denote the matrix of the variation map $\var(h)$ with respect to these bases. 
By \Cref{Lem2.7}, we obtain the following formulas.

\begin{lem}\label{Lemma2.8}
The following formulas hold.  
\begin{enumerate}
\item $V_{T_\Sigma}=aa^t$.
\item $V_{h_1\circ h_2}=V_{h_1}+V_{h_2}+V_{h_1} Q_Y V_{h_2}$.  
\end{enumerate}
Here, $\Sigma$, $h_1$, and $h_2$ are as in \Cref{Lem2.7}. 
Moreover, $a=(a_1,\dots,a_{r})^t$ for $[\Sigma]=\sum_{i=1}^{r}a_i b_i$, and $Q_Y$ is the Gram matrix of the intersection form of $Y$. 
\end{lem}

We use variation maps to compute the second homology group of a $5$-manifold with an open book according to the following formula.

\begin{lem}\label{Lemma2.9}
Let $X$ be a closed, oriented $5$-manifold. 
Suppose that $X$ admits an open book with page $Y$ and monodromy $h\in\Diff_{\partial}(Y)$, where $Y$ is a compact, oriented, simply connected $4$-manifold with connected boundary. 
Then, we have 
$$
H_2(X;\mathbb{Z})\cong\coker\var(h). 
$$
\end{lem}

\begin{proof}
Since $Y$ is simply connected and $\partial Y$ is connected, \cite[Proposition~1]{Ste} gives the exact sequence
$$
0\to H_3(X;\mathbb{Z})\to H_2(Y,\partial Y;\mathbb{Z})\xrightarrow{\var(h)}H_2(Y;\mathbb{Z}) \xrightarrow{j_*} H_2(X;\mathbb{Z})\to 0 
$$
where $j\colon Y\to X$ is a natural inclusion. 
Since $j_*$ is surjective, we obtain the isomorphism. 
\end{proof}

\section{Proof of the main theorem}
We prove the spin$^c$ criterion in \Cref{sec3.1} and \Cref{sec3.2} and the spin criterion in \Cref{sec3.3}.

\subsection{Necessity in the spin$^c$ criterion}\label{sec3.1}

We first prove the necessity of the spin$^c$ criterion without assuming that $X$ is simply connected.

\begin{prop}\label{Prop3.1}
Let $X$ be a closed, oriented $5$-manifold and let $M$ be a closed, oriented $3$-manifold.
If there exists a Lefschetz fibration from $X$ to $M$, then $X$ admits a spin$^c$ structure. 
\end{prop}

\begin{proof}
Let $f\colon X\to M$ be a Lefschetz fibration. 
Denote by $f'$ the submersion $f|_{X\setminus C_f}$, and we have a bundle map $df'\colon T(X\setminus C_f)\to f'^*TM$. 
Since $f'$ is a submersion, the kernel bundle $\ker df'$ is a bundle over $X\setminus C_f$ of rank $2$. 
Then, we have a short exact sequence
$$
0\to \ker df'\to T(X\setminus C_f)\xrightarrow{df'} f'^*TM\to 0. 
$$
Since $X$ and $M$ are oriented, $\ker df'$ is also oriented by this sequence. 
Then, we take the Euler class $e(\ker df')\in H^2(X\setminus C_f;\mathbb{Z})$.

Let $j\colon X\setminus C_f\to X$ be the natural inclusion. 
Then, it induces a homomorphism $j^*\colon H^2(X;\mathbb{Z})\to H^2(X\setminus C_f;\mathbb{Z})$. 
Since $C_f\subset X$ is a $1$-dimensional submanifold, it is an isomorphism. 
Furthermore, an isomorphism $j_2^*\colon H^2(X;\mathbb{Z}_2)\to H^2(X\setminus C_f;\mathbb{Z}_2)$ is also induced from $j$.
By naturality, we have a commutative diagram 
$$
\xymatrix{
H^2(X;\mathbb{Z})\ar[r]^{\kappa}\ar[d]_(0.45){j^*}
&H^2(X;\mathbb{Z}_2)\ar[d]^(0.45){j_2^*} \\
H^2(X\setminus C_f;\mathbb{Z})\ar[r]_(0.48){\kappa'}
&H^2(X\setminus C_f;\mathbb{Z}_2)
}
$$
where $\kappa$ and $\kappa'$ are the reductions of coefficient modulo $2$.

We denote ${j^*}^{-1}(e(\ker df'))$ by $e_f$, and will prove that $\kappa(e_f)=w_2(X)$.
By the above exact sequence and the definition of $j$, we have $j^* TX\cong\ker df'\oplus f'^* TM$. 
Since $M$ is oriented, it is parallelizable. 
Then, we obtain $j_2^* w_2(X)=w_2(\ker df')$. 
Moreover, we obtain $j_2^*(\kappa(e_f))=w_2(\ker df')$ by the above commutative diagram, hence $j_2^*(\kappa(e_f))=j_2^* w_2(X)$. 
Since $j_2^*$ is injective, we obtain $\kappa(e_f)=w_2(X)$, and this implies that $X$ admits a spin$^c$ structure. 
\end{proof}

\begin{rem}
Let $f$ and $e_f$ be as in the proof of \Cref{Prop3.1}.
Let $p\in M$ be a regular value of $f$. 
Suppose that $X$ is connected, and hence the regular fiber $f^{-1}(p)$ is also connected. 
Then, we have $\langle e_f,[f^{-1}(p)]\rangle=\chi(f^{-1}(p))$. 
If $H^2(X;\mathbb{Z})=0$, then $f^{-1}(p)$ is a torus, that is, $f$ is a genus-$1$ Lefschetz fibration. 
\end{rem}

\begin{rem}
By \cite{Gei}, for a closed, oriented, simply connected $5$-manifold $X$, the first Chern class gives us a bijection from the set of homotopy classes of almost contact structures on $X$ to $\{c\in H^2(X;\mathbb{Z})\mid \kappa(c)=w_2(X)\}$. 
Furthermore, by \cite{BNR}, each homotopy class of almost contact structures contains a unique overtwisted contact structure up to isotopy. 
Thus, for a Lefschetz fibration $f$ as in \Cref{Prop3.1}, the class $e_f$ determines a homotopy class of almost contact structures on $X$, and hence an isotopy class of overtwisted contact structures. 
\end{rem}

\subsection{Sufficiency in the spin$^c$ criterion}\label{sec3.2}
We prove the sufficiency by constructing a Lefschetz fibration on every closed, oriented, simply connected, spin$^c$ $5$-manifold as in \Cref{Example2.3}. 
%
%Accordingly, the following construction is devoted to providing a Lefschetz fibration together with diffeomorphisms of its source and target manifolds that preserve this fibration. 

\begin{prop}\label{Prop3.3}
Let $X$ be a closed, oriented, simply connected $5$-manifold. 
If $X$ admits a spin$^c$ structure, then $X$ admits a Lefschetz fibration to $S^3$. 
\end{prop}

\begin{proof}
We first introduce a genus-$1$ Lefschetz fibration from a $4$-manifold to $D^2$ shown in \Cref{Fig3} as in \cite{Jac}.
\begin{figure}
\centering
\includegraphics[width=0.35\linewidth]{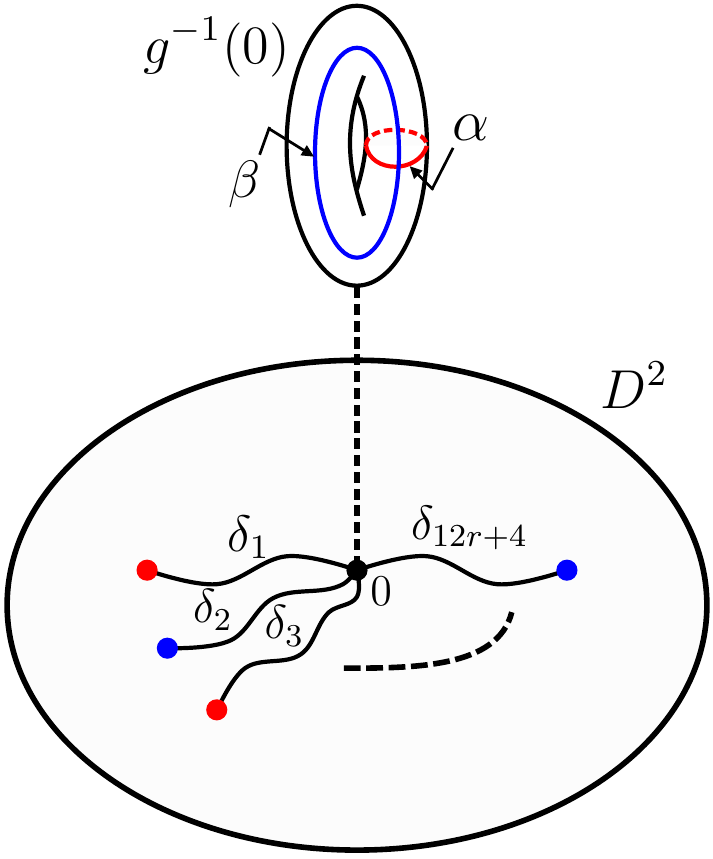}
\caption{Lefschetz fibration $g_{12r+4}$}
\label{Fig3}
\end{figure}
Choose two oriented simple closed curves $\alpha, \beta\subset T^2$ that intersect transversely and positively at a single point.  
For each integer $n\geq 2$, we define a genus-$1$ Lefschetz fibration $g_n\colon Y_n\to D^2$ with $n$ critical points as follows. 
Suppose that the critical values are located on the circle with radius $1/2$, and denote by $\delta_1,\dots,\delta_n$ the Hurwitz system ordered counterclockwise with base point $0\in D^2$. 
Moreover, we identify $g_n^{-1}(0)$ with $T^2$.
Under this identification, we suppose that the vanishing cycle corresponding to $\delta_i$ is isotopic to $\alpha$ when $i$ is odd, and to $\beta$ when $i$ is even.
Here, we orient each thimble $D_i$ corresponding to $\delta_i$ so that its induced orientation on the boundary agrees with the chosen orientation of the corresponding vanishing cycle. 
In this proof, we suppose that $n=12r+4$ for $r\geq 1$, and abbreviate $Y_n$ as $Y$ and $g_n$ as $g$. 
For $i=1,\dots,12r+2$, let $\gamma_i$ be a matching path obtained from $\delta_i$ and $\delta_{i+2}$. 
We orient $\gamma_i$ from the $i$-th critical value to the ($i+2$)-th critical value.
Since the vanishing cycles $\partial D_i$ and $\partial D_{i+2}$ are isotopic, we glue $ D_i$ and $D_{i+2}$ along their boundaries, reversing the orientation of $D_{i+2}$ to obtain the oriented matching sphere $\Sigma_i$. 
We denote by $b_i\in H_2(Y;\mathbb{Z})$ the fundamental class of $\Sigma_i$ for $i=1,\dots,12r+2$, and by $b_0$ that of the regular fiber $g^{-1}(0)$. 
Then, we have the following lemma.

\begin{lem}\label{Lemma3.4}
The homology group $H_2(Y;\mathbb{Z})$ has $b_0,b_1,\dots,b_{12r+2}$ as a basis. 
When $H_2(Y;\mathbb{Z})$ is regarded as a lattice, its Gram matrix with respect to this basis is 
$$
\begin{pmatrix}
0 & 0 & 0 & 0 & 0 & \cdots  & 0 & 0 & 0 & 0 \\ 
0 & -2 & -1 & 1 & 0 & \cdots  & 0 & 0 & 0 & 0 \\ 
0 & -1 & -2 & 1 & 1 & \cdots  & 0 & 0 & 0 & 0 \\ 
0 & 1 & 1 & -2 & -1 & \ddots  & 0 & 0 & 0 & 0 \\ 
0 & 0 & 1 & -1 & -2 & \ddots  & 0 & 0 & 0 & 0 \\ 
\vdots  & \vdots  & \vdots  & \ddots  & \ddots  & \ddots  & \ddots  & \ddots  & \vdots  & \vdots  \\ 
0 & 0 & 0 & 0 & 0 & \ddots  & -2 & -1 & 1 & 0 \\ 
0 & 0 & 0 & 0 & 0 & \ddots  & -1 & -2 & 1 & 1 \\ 
0 & 0 & 0 & 0 & 0 & \cdots  & 1 & 1 & -2 & -1 \\ 
0 & 0 & 0 & 0 & 0 & \cdots  & 0 & 1 & -1 & -2
\end{pmatrix}.
$$
\end{lem}

\begin{proof}
We prove the first statement.  
The handle decomposition of $Y$ associated with $g$ gives $H_2(Y,g^{-1}(0);\mathbb{Z})=\bigoplus_{i=1}^{12r+4}\mathbb{Z}\eta_i$ and $H_3(Y,g^{-1}(0);\mathbb{Z})=0$, where $\eta_i=[D_i,\partial D_i]$. 
Therefore, the long exact sequence of the pair $(Y,g^{-1}(0))$ gives the short exact sequence
$$
0
\to
H_2(g^{-1}(0);\mathbb{Z}) 
\xrightarrow{j'_*}
H_2(Y;\mathbb{Z})
\xrightarrow{j_*}
\ker\partial_*
\to 
0, 
$$
where $j'_*$ and $j_*$ are induced from the inclusions, and $\partial_*\colon H_2(Y, g^{-1}(0);\mathbb{Z})\to H_1(g^{-1}(0);\mathbb{Z})$ is the boundary homomorphism.

We first express $\ker\partial_*$ in terms of $\eta_i$. 
By the definition of the thimbles, $\partial_*(\eta_i)$ is $[\alpha]$ when $i$ is odd, and $[\beta]$ when $i$ is even. 
Since $[\alpha]$ and $[\beta]$ are linearly independent, we obtain
$$
\ker\partial_*=\Bigg\{\sum_{i=1}^{12r+4}a_i \eta_i\;\Bigg|\; \sum_{\text{$i$: odd}}a_i=0\text{ and }\sum_{\text{$i$: even}}a_i=0\Bigg\}. 
$$
It is easy to check that $\eta_i-\eta_{i+2}$ for $1\leq i\leq 12r+2$ form a basis of $\ker\partial_*$.

Since $\Sigma_i$ is obtained by gluing $D_i$ to $D_{i+2}$ with the orientation of $D_{i+2}$ reversed, we have $j_*(b_i)=\eta_i-\eta_{i+2}$. 
Using the basis of $\ker\partial_*$, we define a homomorphism $s\colon\ker\partial_*\to H_2(Y;\mathbb{Z})$ by $s(\eta_i-\eta_{i+2})=b_i$ so that $j_*\circ s=\id$. 
Therefore, the above exact sequence splits and $\im s$ is freely generated by $b_1,\dots, b_{12r+2}$. 
Together with $\im j'_*=\mathbb{Z}b_0$, we obtain
$$
H_2(Y;\mathbb{Z})
=\im j'_*\oplus \im s
=\mathbb{Z}b_0\oplus\Big(\bigoplus_{i=1}^{12r+2}\mathbb{Z}b_i\Big).%
$$ 
Thus, $b_0,b_1,\dots,b_{12r+2}$ form a basis of $H_2(Y;\mathbb{Z})$.

We next compute the Gram matrix with respect to this basis. 
Choose a regular value $p\neq 0$ sufficiently close to $0$ and outside all the matching paths.
The regular fiber $g^{-1}(p)$ is isotopic to $g^{-1}(0)$ and disjoint from every $\Sigma_i$.
Hence, $b_0\cdot b_i=0$ for $i=1,\dots, 12r+2$.  
Moreover, since the two regular fibers are disjoint, we also have $b_0\cdot b_0=0$.

For $i=1,\dots,12r+2$, we have $b_i\cdot b_i=-2$, since the attaching circles of $2$-handles of $Y$ corresponding to the thimbles $D_i$ have framing $-1$. 
By our conventions for the matching paths and vanishing cycles, we obtain $b_i\cdot b_{i+1}=(-1)^{i}$ for $1\leq i\leq 12r+1$.
Moreover, since $\Sigma_i$ and $\Sigma_{i+2}$ share the thimble $D_{i+2}$ with opposite orientations, we obtain $b_i\cdot b_{i+2}=1$ for $1\leq i\leq 12r$. 
For $|i-j|\geq 3$, the embedded spheres $\Sigma_{i}$ and $\Sigma_j$ are disjoint, and hence $b_i\cdot b_j=0$.
\end{proof}

We denote the above matrix by $Q_Y$.
We denote the sublattice $\bigoplus_{i=1}^{12r+2}\mathbb{Z}b_i$ by $L$ and both the restricted bilinear form and its Gram matrix with respect to $b_1,\dots,b_{12r+2}$ by $Q_L$. 
We denote the projection by $\textrm{pr}_{L}\colon H_2(Y;\mathbb{Z})\to L$. 
This lattice admits the following isomorphism.

\begin{lem}\label{Lemma3.5}
We have an isomorphism of lattices 
$$
L\cong E_8(-1)^{\perp r}\perp U^{\perp 2r}\perp A_{2}(-1).
$$ 
\end{lem}

\begin{proof}
For $k\geq 1$, we define $K_k$ to be the lattice of rank $k$ whose Gram matrix $Q_{K_k}$ is defined as 
$$
(Q_{K_k})_{ij}=
\begin{cases}
-2 & (i=j),\\
(-1)^{\min\{i,j\}} & (|i-j|=1),\\
1 & (|i-j|=2),\\
0 & (\text{otherwise}).
\end{cases}
$$
We denote the corresponding basis by $c_1,\dots,c_k$. 
Note that $K_{12r+2}$ is isomorphic to $L$.

We first show that 
$$
K_{12r+2}\cong K_{12r}\perp A_2(-1). 
$$
Let 
\begin{gather*}
a=(1,0,2,-1,2,-2,1,-2,0,-1,0,0),\hspace{10pt}
a'=(0,1,1,1,2,0,2,-1,1,-1,0,0), 
\end{gather*}
and denote their $i$-th entries by $a_i$ and $a'_i$, respectively. 
Replacing $c_{12r+1}$ and $c_{12r+2}$ by
\begin{gather*}
c'_{12r+1}=c_{12r+1}+\sum_{i=0}^{r-1}\sum_{j=1}^{12}a_j c_{12i+j}, \hspace{10pt}
c'_{12r+2}=-c_{12r+2}-\sum_{i=0}^{r-1}\sum_{j=1}^{12}a'_j c_{12i+j}, 
\end{gather*}
respectively, we obtain a new basis. 
Let $T$ be the corresponding matrix for changing the basis. 
Then, $\det T=-1$, and a direct computation gives 
$$
T^t Q_{K_{12r+2}} T=
\begin{pmatrix}
Q_{K_{12r}} & 0  & 0 \\
0   & -2 & 1 \\
0   & 1  & -2
\end{pmatrix}. 
$$
Therefore, the above isomorphism holds. 

We suppose that $r\geq 2$.
Then, we show that
$$
K_{12r}\cong K_{12}\perp K_{12(r-1)}. 
$$
Replacing $c_{13}$ and $c_{14}$ by 
\begin{gather*}
c'_{13}=c_{13}+\sum_{i=1}^{12}a_i c_{i}, 
\hspace{10pt}
c'_{14}=c_{14}+\sum_{i=1}^{12}a'_i c_{i}
\end{gather*}
respectively, we obtain a new basis.
Let $T'$ be the matrix associated with the change of the basis. 
Then, $\det T'=1$, and a direct computation gives  
$$
T'^t Q_{K_{12r}} T'=
\begin{pmatrix}
Q_{K_{12}} & 0 \\
0 & Q_{K_{12(r-1)}}
\end{pmatrix}.
$$
Therefore, the required isomorphism holds. 
Iterating this isomorphism, we obtain $K_{12r}\cong K_{12}^{\perp r}$.

Finally, direct computations show that $K_{12}$ is even, indefinite, and unimodular, and that $Q_{K_{12}}$ has two positive eigenvalues and ten negative eigenvalues. 
Therefore, by \cite[Chapter~14, Corollary~1.3(i)]{Huy}, we obtain 
$$
K_{12}\cong E_8(-1)\perp U^{\perp 2}. 
$$
Combining these isomorphisms, we obtain the desired isomorphism. 
\end{proof}

Along this orthogonal sum, we finally construct the desired diffeomorphisms.
For the constructions, we prepare two lemmas. 
\Cref{Lemma3.6} describes all elements of square $-2$ in $L$. 
\Cref{Lemma3.7} realizes every element of square $-2$ in $H_2(Y;\mathbb{Z})$ by an embedded sphere.

\begin{lem}\label{Lemma3.6}
For $x\in L$ with $x^2=-2$, let $s_x\colon L\to L$ be the reflection, that is, $s_x(y)=y+(x\cdot y)x$. 
We denote by $S\subset O(L)$ the subgroup generated by $s_{b_1},\dots,s_{b_{12r+2}}$, and set $\Delta=S b_1$. 
Then, 
$$
\Delta=\{x\in L\mid x^2=-2\}.
$$
\end{lem}

\begin{proof}
We first prove that $(L,\Delta)$ is a vanishing lattice; see \cite[Definition~2.1]{Ebe} for the definition.
We begin by proving condition (iii), that is, $\Delta$ is a $\Gamma_{\Delta}$-orbit.
Here, $\Gamma_{\Delta}\subset O(L)$ is the subgroup generated by the reflections $s_{x}$ with $x\in\Delta$. 
It suffices to prove that $S=\Gamma_{\Delta}$. 
It follows from the definition of $S$ that $S\subset\Gamma_{\Delta}$. 
Conversely, suppose that $t\in\Gamma_{\Delta}$. 
Then, there exist $x_i\in\Delta$ and $k\geq 0$ such that $t=s_{x_1}\cdots s_{x_k}$. 
By the definition of $\Delta$, we may write $x_i=t_i(b_1)$ for some $t_i\in S$.
It is easy to verify that $s_{t_i(b_1)}=t_i s_{b_1} t_i^{-1}$. 
Then, we have $t=t_1 s_{b_1} t_1^{-1}\cdots t_k s_{b_1} t_k^{-1}$. 
Since $t_i, s_{b_1}\in S$, we obtain $t\in S$. 
Consequently, $S=\Gamma_{\Delta}$, and hence $\Delta=\Gamma_{\Delta} b_1$ which verifies condition (iii).
We next verify condition (i). 
For each $x\in\Delta$, there exists $t\in S$ such that $x=t(b_1)$. 
Since $t\in O(L)$ and $b_1\cdot b_1=-2$, we obtain $x\cdot x=-2$ as desired. 
Finally, condition (ii) follows because $\Delta$ contains the basis $b_1,\dots,b_{12r+2}$ of $L$, and hence $\Delta$ generates $L$.
Furthermore, since $b_2\cdot b_3=1$, condition (iv) follows.

We next show that $(L,\Delta)$ is complete; see \cite[Definition~2.2]{Ebe} for the definition. 
We set 
\begin{gather*}
\omega_1=(s_{b_2} s_{b_3} s_{b_5} s_{b_6} s_{b_8} s_{b_{10}})(b_{11}), \quad
\omega_2=b_9, \\
\phi_1=\omega_1-(s_{b_9} s_{b_8} s_{b_6} s_{b_4} s_{b_2})(b_2), \quad
\phi_2=\phi_1-b_1, \\
\phi'_1=\omega_1-(s_{b_7} s_{b_5} s_{b_4} s_{b_6} s_{b_7} s_{b_9})(b_{11}), \quad
\phi'_2=\phi'_1+b_{12}. 
\end{gather*}
Let $U_1$ and $U_2$ be submodules of $L$ generated by $\phi_1, \phi_2$ and $\phi'_1, \phi'_2$, respectively.
A direct computation shows that $\phi_i^2=0$ for $i=1,2$ and $\phi_1\cdot\phi_2=1$. 
Similarly, we obtain ${\phi'}_i^2=0$ for $i=1,2$ and $\phi'_1\cdot\phi'_2=1$.
Therefore, $U_1$ and $U_2$ are each isomorphic to the hyperbolic plane.
Since $\phi_i\cdot \phi _j'=0$ for $i,j\in\{1,2\}$, the sublattice $U_1+U_2$ of $L$ is isomorphic to $U_1\perp U_2$. 
We define 
$$
\widetilde{U}=\{x\in L\mid x\cdot y=0 \text{ for all }y\in U_1+U_2 \}. 
$$
Since $U_1\perp U_2$ is unimodular, we obtain $L=\widetilde{U}\perp U_1\perp U_2$. 
Direct computations give $\omega_1,\omega_2\in\widetilde{U}$ and $\omega_1\cdot\omega_2=1$. 
Since $\omega_1,\omega_2\in\Delta$, condition (i) holds. 
Moreover, by the definitions as above, we have $\omega_1,\omega_2,\omega_1-\phi_1,\phi_1-\phi_2, \omega_1-\phi'_1, \phi'_1-\phi'_2\in\Delta$. 
Therefore, condition (ii) also holds. 
Consequently, $(L,\Delta)$ is a complete vanishing lattice.

Since $(L,\Delta)$ is a complete vanishing lattice, \cite[Proposition 2.5]{Ebe} gives
$$
\Delta=\{x\in L\mid x^2=-2\text{ and }x\cdot L=\mathbb{Z}\}. 
$$
Here, $x\cdot L=\{x\cdot y\mid y\in L\}$. 
We show that $x\cdot L=\mathbb{Z}$ for any $x\in L$ satisfying $x^2=-2$.
We have $x=\sum_{i=1}^{12r+2}a_i b_i$ for some $a_i\in\mathbb{Z}$. 
Let $d\geq 1$ be the greatest common divisor of $x\cdot b_i$ for $1\leq i\leq 12r+2$. 
Then, $x\cdot L=d\mathbb{Z}$. 
Since $x^2=-2$, $d$ must be $1$ or $2$.
Suppose that $d=2$. 
Then, we have $Q_L a\equiv 0 \pmod 2$, where $a=(a_1,\dots,a_{12r+2})^t$. 
Since $\det Q_L=3$ by \Cref{Lemma3.5}, $Q_L$ is invertible over $\mathbb{Z}_2$. 
Hence, all $a_i$ are even and $x$ can be written as $2y$ for some $y\in L$. 
Since $x^2=-2$, we have $2y^2=-1$, which contradicts $y^2\in\mathbb{Z}$. 
Therefore, $d=1$, which gives the desired equation. 
\end{proof}

\begin{lem}\label{Lemma3.7}
For $x\in H_2(Y;\mathbb{Z})$ with $x^2=-2$, there exists an embedded sphere $\Theta\subset \Int Y$ with $x=[\Theta]$. 
Moreover, $\Theta$ can be chosen so that there exist $h_{x}\in\Diff_{\partial}(Y)$ and $\rho_x\in\Diff_{\partial}(D^2)$ such that $[h_{x}]=[T_{\Theta}]$ in $\mathrm{Mod}(Y,\partial Y)$, $\rho_x$ preserves $g(C_g)$ setwise, and the following diagram commutes:
$$
\xymatrix{
Y\ar[r]^{h_{x}}\ar[d]_(0.45){g} & Y\ar[d]^(0.45){g} \\
D^2\ar[r]_{\rho_x} & D^2. 
}
$$
\end{lem}

\begin{proof}
We first construct a matching sphere $\Theta'\subset\Int Y$ with $\mathrm{pr}_L([\Theta'])=u$ for each $u\in L$ with $u^2=-2$.
By \Cref{Lemma3.6}, $u\in\Delta$ follows. 
By the definition of $\Delta$, we can write $u=(s_{b_{i_1}}\cdots s_{b_{i_k}})(b_1)$ for some $i_1,\dots,i_k$ and $k\geq 0$. 
Since $y\cdot b_0=0$ for every $y\in H_2(Y;\mathbb{Z})$, we obtain $u=\mathrm{pr}_L((T_{\Sigma_{i_1}}\circ\cdots\circ T_{\Sigma_{i_k}})_{*}(b_1))$.

Let $D(\gamma_i)$ be a sufficiently small disk as a neighborhood of $\gamma_i$, containing no critical values other than the endpoints of $\gamma_i$. 
Then, $g|_{g^{-1}(D(\gamma_i))}\colon g^{-1}(D(\gamma_i))\to D(\gamma_i)$ is a genus-$1$ Lefschetz fibration with exactly two critical points.
By applying \cite[Corollary~4.7]{FL}, we obtain $h'_i\in\Diff_\partial(g^{-1}(D(\gamma_i)))$ with $h'_i\simeq T_{\Sigma_i}$ relative to $g^{-1}(\partial D(\gamma_i))$ and a half twist $\rho_i\in\Diff_\partial(D(\gamma_i))$ exchanging the two critical values. 
They satisfy $g|_{g^{-1}(D(\gamma_i))}\circ h'_i=\rho_i\circ g|_{g^{-1}(D(\gamma_i))}$.
We extend these two diffeomorphisms by the identity to $Y$ and $D^2$, respectively, and denote them by the same symbols.  
Set $h'\in\Diff_\partial(Y)$ by $h'_{i_1}\circ\cdots\circ h'_{i_k}$ and $\rho'\in\Diff_{\partial}(D^2)$ by $\rho_{i_1}\circ\cdots\circ\rho_{i_k}$. 
Then, we obtain $g\circ h'=\rho'\circ g$. 
It follows that $\Theta'=h'(\Sigma_1)$ is a matching sphere with matching path $\rho'\circ\gamma_1$. 
Since $h'_i\simeq T_{\Sigma_i}$, we obtain $[\Theta']=h_*'(b_1)= (T_{\Sigma_{i_1}}\circ\cdots\circ T_{\Sigma_{i_k}})_*(b_1)$, and hence $u=\mathrm{pr}_L([\Theta'])$.

We now prove the lemma.
For $x\in H_2(Y;\mathbb{Z})$ with $x^2=-2$, we have $\mathrm{pr}_L(x)^2=-2$.
Therefore, the preceding construction gives a matching sphere $\Theta'\subset\Int Y$ satisfying $\mathrm{pr}_L(x)=\mathrm{pr}_L([\Theta'])$.
Since $\ker\mathrm{pr}_L=\mathbb{Z}b_0$, there exists $m\in\mathbb{Z}$ such that $x=[\Theta']+mb_0$. 
Let $D(\gamma)$ be a disk as a neighborhood of the matching path $\gamma=\rho'\circ\gamma_1$ for $\Theta'$ containing no critical values other than its endpoints. 
By applying \cite[Corollary~4.7]{FL} to the Lefschetz fibration $g|_{g^{-1}(D(\gamma))}\colon g^{-1}(D(\gamma))\to D(\gamma)$, we obtain $h''\in\Diff_{\partial}(g^{-1}(D(\gamma)))$ with $h''\simeq T_{\Theta'}$ relative to $g^{-1}(\partial D(\gamma))$, and a half twist $\rho_x\in\Diff_{\partial}(D(\gamma))$ exchanging two critical values such that $g|_{g^{-1}(D(\gamma))}\circ h''=\rho_x\circ g|_{g^{-1}(D(\gamma))}$.
Let $\Phi\colon g^{-1}(D(\gamma))\to g^{-1}(D(\gamma))$ be the diffeomorphism associated with $\Theta'$ as constructed in \cite{FL}. 
Note that $\Phi$ need not be the identity on $g^{-1}(\partial D(\gamma))$ and satisfies $g|_{g^{-1}(D(\gamma))}\circ\Phi=g|_{g^{-1}(D(\gamma))}$. 
We set $h_x=\Phi^m\circ h''\circ\Phi^{-m}$.
Then, $h_x\in\Diff_{\partial}(g^{-1}(D(\gamma)))$ because $h''$ is the identity near $g^{-1}(\partial D(\gamma))$. 
Moreover, $g|_{g^{-1}(D(\gamma))}\circ h_x=\rho_x\circ g|_{g^{-1}(D(\gamma))}$. 
Define $\Theta=\Phi^m(\Theta')$. 
Then, we obtain $h_x\simeq T_{\Theta}$ relative to $g^{-1}(\partial D(\gamma))$. 
Furthermore, \cite[Corollary~4.10]{FL} gives $[\Theta]=[\Theta']+mb_0=x$. 
Finally, we extend $h_x$ and $\rho_x$ by the identity to $Y$ and $D^2$, and denote the obtained ones by the same symbols.
Then, we have $g\circ h_x=\rho_x\circ g$, and $\rho_x$ preserves $g(C_{g})$ setwise. 
Moreover, the above isotopy also extends by the identity, and hence $h_x\simeq T_{\Theta}$ relative to $\partial Y$ follows. 
\end{proof}

By \Cref{Lemma3.5}, we have $H_2(Y;\mathbb{Z})\cong\mathbb{Z}b_0\perp E_8(-1)^{\perp r}\perp U^{\perp 2r}\perp A_2(-1)$. 
In particular, we may regard $H_2(Y;\mathbb{Z})$ as an orthogonal sum of $\mathbb{Z}b_0\perp A_2(-1)$ and $r$ copies of $E_8(-1)$ and $U^{\perp 2}$. 
We work under this identification as follows. 
Since these pieces are orthogonal, when we construct $h\in\Diff_{\partial}(Y)$ as a composition of diffeomorphisms for each piece using \Cref{Lemma3.7}, $\coker\var h$ is isomorphic to the direct sum of the cokernels of the corresponding variation maps. 
Then, \Cref{Lemma2.9} is used to compute the second homology group of the constructed $5$-manifold.

We consider the case of $E_8(-1)$. 
We denote by $e_1,\dots,e_8$ the standard basis and by $Q_{E_8(-1)}$ the Gram matrix associated with this basis. 
Regarding $E_8(-1)$ as a sublattice of $H_2(Y;\mathbb{Z})$, we take the corresponding elements $e^*_1,\dots,e^*_8\in H_2(Y,\partial Y;\mathbb{Z})$ and denote by $E^*$ the $\mathbb{Z}$-module generated by these elements. 
Since $e_i^2=-2$ for each $i$, \Cref{Lemma3.7} provides an embedded sphere $\Theta_i\subset\Int Y$ representing $e_i$. 
It also provides the diffeomorphisms $F_{e_i}\in\Diff_{\partial}(Y)$ and $\upsilon_{e_i}\in\Diff_{\partial}(D^2)$ such that $[F_{e_i}]=[T_{\Theta_i}]$ in $\mathrm{Mod}(Y,\partial Y)$, $\upsilon_{e_i}$ preserves $g(C_g)$ setwise, and $g\circ F_{e_i}=\upsilon_{e_i}\circ g$.
For $1\leq m\leq 8$, we define $F_m=F_{e_m}\circ\cdots\circ F_{e_1}$, $F_0=\id$, $\upsilon_m=\upsilon_{e_m}\circ\cdots\circ\upsilon_{e_1}$, and $\upsilon_0=\id$. 
We write $\widehat{V}_{F_m}$ for the matrix of $\var(F_m)|_{E^*}\colon E^*\to E_8(-1)$ with respect to the above bases. 
We claim that the upper-left ($m\times m$) block of the matrix $\widehat{V}_{F_m}$ belongs to $GL_m(\mathbb{Z})$, and all other entries are $0$.
To show this, we apply \Cref{Lemma2.8} repeatedly to obtain
$$
\widehat{V}_{F_m}=\sum_{i=1}^m(I_8+\varepsilon_{m}\varepsilon_{m}^t Q_{E_8(-1)})\cdots(I_8+\varepsilon_{i+1}\varepsilon_{i+1}^t Q_{E_8(-1)})\varepsilon_{i}\varepsilon_{i}^t. 
$$
Here, $\varepsilon_i\in\mathbb{Z}^8$ is the column vector with $i$-th entry $1$ and all other entries $0$, and $I_8$ is the identity matrix. 
When $m=0$, set $\widehat{V}_{F_0}=0$. 
Since each $\varepsilon_{j}^t Q_{E_8(-1)}$ is a row vector, each $I_8+\varepsilon_{j}\varepsilon_{j}^t Q_{E_8(-1)}$ changes only the $j$-th entry of a column vector.  
Hence, for $1\leq j\leq m$, the $j$-th column $\widehat{V}_{F_m}\varepsilon_j$ of $\widehat{V}_{F_m}$ differs from $\varepsilon_j$ only in entries $j+1,\dots,m$. 
Moreover, its entries for $m+1,\dots,8$ are $0$. 
Furthermore, $\widehat{V}_{F_m}\varepsilon_j$ is $0$ for $m+1\leq j\leq8$. 
Thus, the claim follows. 
Since the upper-left ($m\times m$) block is unimodular and the other entries are $0$, we conclude that $\coker \widehat{V}_{F_{m}}\cong\mathbb{Z}^{8-m}$.

We consider the case of $U^{\perp 2}$. 
Let $u_1,u_2$ and $v_1,v_2$ be the standard bases of the first and second copies of $U$, respectively. 
For an integer $d\geq 1$, we define 
\begin{gather*}
w_1=u_1-u_2,\quad
w_2=v_1-v_2,\quad
w_3=u_1+v_1-v_2,\quad
w_4=u_1-u_2+dv_1. 
\end{gather*}
Since $w_i^2=-2$ for each $i$, \Cref{Lemma3.7} provides an embedded sphere $\Theta_i\subset\Int Y$ representing $w_i$. 
It also provides the associated diffeomorphisms $G'_{w_i}\in\Diff_{\partial}(Y)$ and $\sigma'_{w_i}\in\Diff_{\partial}(D^2)$ for $1\leq i\leq 4$. 
We define $G_d=G_{w_4}\circ G_{w_3}\circ G_{w_2}\circ G_{w_1}$ and $\sigma_d=\sigma_{w_4}\circ \sigma_{w_3}\circ \sigma_{w_2}\circ \sigma_{w_1}$. 
With respect to the basis $u_1,u_2,v_1,v_2$ and its corresponding elements, the matrix of the restricted variation map of $G_d$ is 
$$
\widehat{V}_{G_d}=
\begin{pmatrix}
0 & -d & d & 0 \\ 
0 & 1+d & -1-d & 1 \\ 
-d & 1-d^2 & d+d^2 & -d \\ 
0 & -1 & 0 & 0
\end{pmatrix}. 
$$
Since the Smith normal form of $\widehat{V}_{G_d}$ is $\mathrm{diag}(1,1,d,d)$, we obtain $\coker \widehat{V}_{G_d}\cong(\mathbb{Z}/d\mathbb{Z})^2$.

Finally, we consider the case of $\mathbb{Z}b_0\perp A_2(-1)$.
Denote by $a_1, a_2$ the standard basis of $A_2(-1)$.
We set $b=b_0+a_1$.
Then, we have $b^2=a_1^2=a_2^2=-2$. 
By \Cref{Lemma3.7}, we choose the associated diffeomorphisms $H_b, H_{a_1}, H_{a_2}\in\Diff_{\partial}(Y)$ and $\tau_{b}, \tau_{a_1}, \tau_{a_2}\in\Diff_{\partial}(D^2)$ for $b, a_1, a_2$, respectively. 
Then, we define $H=H_{b}\circ H_{a_1}\circ H_{a_2}$ and $\tau=\tau_{b}\circ \tau_{a_1}\circ \tau_{a_2}$. 
With respect to the basis $b_0, a_1, a_2$ and the corresponding elements, the matrix of the restricted variation map of $H$ is 
$$
\widehat{V}_{H}=
\begin{pmatrix}
1 & -1 & -1 \\ 
1 & 0 & 0 \\ 
0 & 0 & 1 \\ 
\end{pmatrix}, 
$$
Since $\det \widehat{V}_H=1$, we conclude that $\coker \widehat{V}_H=0$.

Let $i(X)$ denote the Barden's invariant.  
By assumption, $X$ is spin$^c$. 
By \cite[Lemma~2.4, Corollary~2.4.1]{Bar}, it is equivalent to that $i(X)$ is $0$ or $\infty$. 
Recall that $i(X)=0$ means that $X$ is spin namely $w_2(X)=0$, and $i(X)=\infty$ means that $w_2(X)\neq 0$ but $w_2(X)|_{\mathrm{Tor\;}H_2(X;\mathbb{Z})}=0$, where we regard $w_2(X)\in\mathrm{Hom}(H_2(X;\mathbb{Z}),\mathbb{Z}_2)$. 
Moreover, by \cite[Lemma~E, Lemma~F]{Bar}, there exist $k,\ell\in\mathbb{Z}_{\geq 0}$ and $d_i\geq 2$ such that 
$$
H_2(X;\mathbb{Z})\cong\mathbb{Z}^k\oplus\bigoplus_{i=1}^{\ell}(\mathbb{Z}/d_i \mathbb{Z})^2.
$$
Note that, when $i(X)=\infty$, $k\geq 1$ follows.

We first assume that $i(X)=0$. 
Following the construction in \Cref{Example2.3}, we construct a Lefschetz fibration $f\colon X'\to S^3$ from $g$ and $h$ so that $X'$ is diffeomorphic to $X$ as follows. 
Independently of the choice of $h$, the resulting manifold $X'$ is simply connected and spin. 
Since $Y$ is simply connected, van Kampen's theorem implies that $X'$ is simply connected. 
The open book on $X'$ gives $j^* w_2(X')=w_2(Y)$, where $j\colon Y\to X'$ is the inclusion. 
Moreover, $j^*$ is injective by the exact sequence of $(X',Y)$.
Indeed, Poincar\'e duality and the open book on $X'$ give $H^2(X',Y;\mathbb{Z}_2)\cong H_3(Y;\mathbb{Z}_2)$, and the latter vanishes because $Y$ admits a Lefschetz fibration over $D^2$.
Since $Y$ is spin, we obtain $w_2(X')=0$.
Thus, by \cite[Theorem~2.3]{Bar}, it suffices to choose $h$ and $r$ so that $H_2(X';\mathbb{Z})\cong H_2(X;\mathbb{Z})$.

We assume that $\max\{\lfloor\frac{k}{8}\rfloor+1,\ell\}\leq r$.
We take integers $0\leq m_i\leq 8$ for $1\leq i\leq r$ so that $\sum_{i=1}^{r}(8-m_i)=k$. 
As in the preceding construction, for the $i$-th $E_8(-1)$ in \Cref{Lemma3.5}, we obtain the diffeomorphisms $F^{(i)}_{m_i}\in\Diff_{\partial}(Y)$ and $\upsilon^{(i)}_{m_i}\in\Diff_{\partial}(D^2)$.  
Then, $\coker\widehat{V}_{F^{(i)}_{m_i}}\cong\mathbb{Z}^{8-m_i}$. 
For the $i$-th $U^{\perp 2}$, we take the diffeomorphisms $G^{(i)}_{d_i}\in\Diff_{\partial}(Y)$ and $\sigma_{d_i}^{(i)}\in\Diff_{\partial}(D^2)$ where $d_i\geq 1$. 
Then, $\coker\widehat{V}_{G^{(i)}_{d_i}}\cong(\mathbb{Z}/d_i\mathbb{Z})^2$. 
For $\ell+1\leq i\leq r$, we set $d_i=1$.
For $\mathbb{Z}b_0\perp A_2(-1)$, we take the diffeomorphisms $H\in\Diff_{\partial}(Y)$ and $\tau\in\Diff_{\partial}(D^2)$. 
Then, $\coker\widehat{V}_H=0$. 
We define 
\begin{align*}
h=H\circ G^{(r)}_{d_r}\circ\cdots\circ G^{(1)}_{d_1}\circ F^{(r)}_{m_r}\circ\cdots\circ F^{(1)}_{m_1}, 
\hspace{7pt}
\text{and}
\hspace{9pt}
\rho=\tau\circ\sigma_{d_r}^{(r)}\circ\cdots\circ\sigma_{d_1}^{(1)}\circ\upsilon^{(r)}_{m_r}\circ\cdots\circ\upsilon^{(1)}_{m_1}. 
\end{align*}
Then, $g\circ h=\rho\circ g$, and $\rho$ preserves $g(C_g)$ setwise. 
Using \Cref{Lemma2.9}, we obtain 
$$
H_2(X';\mathbb{Z})\cong\coker\var(h)\cong\mathbb{Z}^k\oplus\bigoplus_{i=1}^{\ell}(\mathbb{Z}/d_i \mathbb{Z})^2\cong H_2(X;\mathbb{Z}). 
$$ 
Therefore, $X'$ is diffeomorphic to $X$. 
Hence, we conclude that every closed, simply connected $5$-manifold $X$ with $i(X)=0$ admits a Lefschetz fibration into $S^3$.

We next consider the case $i(X)=\infty$. 
For this case, we replace $g$ with a Lefschetz fibration obtained by blowing up its source manifold at a regular point. 
We already have the diffeomorphisms $h$ and $\rho$. 
After isotopies relative to the boundaries, we have assumed that they are the identity near the boundaries. 
Take a regular value $q\in D^2$ near the boundary and a regular point $p\in g^{-1}(q)$ of $g$.
Denoting by $\mu\colon\widetilde{Y}\to Y$ the blow-up at $p$, we define a Lefschetz fibration $\widetilde{g}=g\circ\mu\colon\widetilde{Y}\to D^2$. 
Indeed, this is a genus-$1$ Lefschetz fibration with $n+1$ critical points.

Using the above $h$, we next define $\widetilde{h}\in\Diff_{\partial}(\widetilde{Y})$ as follows.
We may take a sufficiently small open ball $D$ about $p$ so that $h|_{D}=\id$.
Recall that, by the definition of the blow-up, the restriction $\mu|_{\widetilde{Y}\setminus\mu^{-1}(p)}$ is a diffeomorphism. 
Then, we define 
$$
\widetilde{h}=
\begin{cases}
\id, & (\text{on }\mu^{-1}(D)),\\
(\mu|_{\widetilde{Y}\setminus\mu^{-1}(p)})^{-1}\circ h\circ \mu, & (\text{on }\widetilde{Y}\setminus\mu^{-1}(p)).
\end{cases}
$$
Since the two definitions agree on $\mu^{-1}(D\setminus\{p\})$, they define $\widetilde{h}\in\Diff_{\partial}(\widetilde{Y})$ satisfying $\mu\circ\widetilde{h}=h\circ\mu$.
Together with $\rho\circ g=g\circ h$, we obtain the commutative diagram
$$
\xymatrix{
\widetilde{Y}\ar[r]^{\widetilde{h}}\ar[d]_(0.4){\widetilde{g}} & \widetilde{Y}\ar[d]^(0.4){\widetilde{g}} \\
D^2\ar[r]_{\rho} & D^2. 
}
$$
The only new critical value is $g(p)$. 
Since $h(p)=p$, we have $\rho(g(p))=g(p)$, and hence $\rho$ also preserves $\widetilde{g}(C_{\widetilde{g}})$ setwise.

Let $\widetilde{f}\colon\widetilde{X}\to S^3$ be the Lefschetz fibration constructed as in \Cref{Example2.3} using $\widetilde{g}\colon\widetilde{Y}\to D^2$ together with $\widetilde{h}$ and $\rho$. 
To compute $H_2(\widetilde{X};\mathbb{Z})$, we give a formula in terms of $H_2(X';\mathbb{Z})$. 
Under the identifications that $H_2(\widetilde{Y},\partial\widetilde{Y};\mathbb{Z})\cong H_2(Y,\partial Y;\mathbb{Z})\oplus\mathbb{Z}[\mu^{-1}(p)]$ and $H_2(\widetilde{Y};\mathbb{Z})\cong H_2(Y;\mathbb{Z})\oplus\mathbb{Z}[\mu^{-1}(p)]$, we obtain
$$
\var(\widetilde{h})(x)=(\var(h)(y),0), 
$$
where $x\in H_2(\widetilde{Y},\partial\widetilde{Y};\mathbb{Z})$ corresponds to $(y,s[\mu^{-1}(p)])\in H_2(Y,\partial Y;\mathbb{Z})\oplus\mathbb{Z}[\mu^{-1}(p)]$ for some $s\in\mathbb{Z}$. 
This formula follows because $\widetilde{h}$ is the identity near $\mu^{-1}(p)$ and agrees with $h$ away from $\mu^{-1}(p)$ under the identification given by $\mu$.
Using this formula and \Cref{Lemma2.9}, we obtain
$$
H_2(\widetilde{X};\mathbb{Z})\cong H_2(X';\mathbb{Z})\oplus\mathbb{Z}.
$$

Since $\widetilde{Y}$ is simply connected and non-spin, $\widetilde{X}$ is also simply connected and non-spin. 
Furthermore, the existence of a Lefschetz fibration and \Cref{Prop3.1} imply that $i(\widetilde{X})=\infty$.
Finally, we choose $h$ to realize the prescribed second homology group. 
Since $i(X)=\infty$, we have $k\geq 1$. 
Therefore, we replace only the condition on $m_i$ in the preceding construction with $\sum_{i=1}^{r}(8-m_i)=k-1$. 
All other choices remain the same. 
Then, we obtain 
$$
H_2(\widetilde{X};\mathbb{Z})\cong \mathbb{Z}^k\oplus \bigoplus_{i=1}^\ell(\mathbb{Z}/d_i\mathbb{Z})^2\cong H_2(X;\mathbb{Z}). 
$$
Since $i(\widetilde{X})=i(X)=\infty$, the classification of simply connected $5$-manifolds in \cite{Bar} implies that $\widetilde{X}$ is diffeomorphic to $X$.
Therefore, any closed, oriented, simply connected $5$-manifold $X$ with $i(X)=\infty$ admits a Lefschetz fibration into $S^3$. 
\end{proof}

\subsection{A spin criterion}\label{sec3.3}
The construction in the proof of \Cref{Prop3.3} shows that every closed, oriented, simply connected spin $5$-manifold admits an allowable genus-$1$ Lefschetz fibration into $S^3$. 
In the converse direction, we give a criterion for determining whether the source manifold of a Lefschetz fibration is spin.

\begin{prop}
Let $X$ be a closed, oriented $5$-manifold.
If $X$ admits an allowable genus-$1$ Lefschetz fibration into $S^3$, then $X$ is spin. 
\end{prop}

\begin{proof}
Let $f\colon X\to S^3$ be an allowable genus-$1$ Lefschetz fibration. 
In what follows, we fix the standard open book on $S^3$. 
We denote a page by $N\cong D^2$, the binding by $B$, and the projection by $\pi_B\colon S^3\setminus B\to S^1$. 
Each page $N$ is oriented by the orientations of $S^3$ and $S^1$ along $\pi_B$. 
By \cite{Sko}, after an ambient isotopy, we may suppose that $f(C_f)$ is positively transverse to each page of this open book. 
That is, $\pi_B|_{f(C_f)}\colon f(C_f)\to S^1$ is an orientation-preserving submersion. 
Note that $f(C_f)\cap B=\emptyset$ holds. 
We denote the Lefschetz fibration after isotopy also by $f$, which is also allowable.
Then, $f$ induces an open book on $X$ as follows.

\begin{lem}\label{Lemma3.9}
Let $f\colon X\to S^3$ be a Lefschetz fibration, where $X$ is a closed, oriented $5$-manifold, and fix an open book on $S^3$ as above.
Then, $X$ admits an open book with page $Y=f^{-1}(N)$, binding $B'=f^{-1}(B)$, and projection $\pi_{B'}=\pi_B\circ f\colon X\setminus B'\to S^1$. 
Furthermore, $f|_{Y}\colon Y\to N$ is a Lefschetz fibration with critical point set $C_f\cap Y$, where $N=\overline{\pi_{B}^{-1}(\theta)}$ and $Y=\overline{\pi_{B'}^{-1}(\theta)}$ for a fixed $\theta\in S^1$. 
\end{lem}

\begin{proof}
We first verify that $B'\subset X$ is a submanifold with trivial normal bundle. 
Since $f$ is transverse to $B$, $B'$ is a submanifold of $X$.
By the definition of $B'$, $\nu B'\cong(f|_{B'})^*(\nu B)$, where $\nu$ denotes the normal bundle. 
Since $\nu B$ is trivial, $\nu B'$ is also trivial.

We give a diffeomorphism $\Psi\colon{B}'\times D^2\to N({B}')$ that makes the following diagram commute. 
$$
\xymatrix@C=1em@R=1.7em{
B'\times(D^2\setminus\{0\})\ar[rr]^(0.55){\Psi}\ar[dr]_{A_{B'}}
& & N(B')\setminus{B}' \ar[dl]^(0.5){\pi_{B'}} \\
& S^1. &
}
$$
First, by the definition of the open book on $S^3$, there is a diffeomorphism $\psi\colon B\times D^2\to N(B)$ that makes the following diagram commute.  
$$
\xymatrix@C=1em@R=1.7em{
B\times(D^2\setminus\{0\})\ar[rr]^(0.55){\psi}\ar[dr]_{A_B}
& & N(B)\setminus B \ar[dl]^(0.5){\pi_B} \\
& S^1. &
}
$$
Choose a tubular neighborhood $N(B')$ so that $N(B')\subset f^{-1}(N(B))$. 
We define $\xi\colon N(B')\to D^2$ by $\mathrm{pr}_2\circ\psi^{-1}\circ f$, where $\mathrm{pr}_2$ is the projection to the second factor. 
Moreover, we denote by $\lambda\colon N({B}')\to{B}'$ the projection of the tubular neighborhood.
By taking $N({B}')$ sufficiently small, $(\lambda,\xi)\colon N({B}')\to{B}'\times D^2$ is a diffeomorphism. 
It follows from the definition of $\xi$ and $\lambda$, and the compactness of $B'$. 
We define $\Psi=(\lambda,\xi)^{-1}$.

We verify that the diagram commutes.
For $x\in N({B}')\setminus{B}'$, there exist $y\in B$ and $z\in D^2\setminus\{0\}$ such that $f(x)=\psi(y,z)$.
By definition, $\xi(x)=z$. 
Therefore, 
$$
\pi_B\circ f(x)=\pi_B\circ\psi(y,z)=\frac{z}{|z|}=A_{B'}(\lambda(x),\xi(x)), 
$$
which verifies the claim. 
Moreover, $\Psi$ maps ${B}'\times\{0\}$ to ${B}'$.

We next verify that $\pi_{B'}=\pi_B\circ f$ is a fiber bundle. 
Around ${B}'$, $\pi_{B'}$ is regarded as $A_{B'}$. 
Thus, it remains to consider the complement of a small tubular neighborhood of $B'$. 
Let $N'({B}')$ be a tubular neighborhood of ${B}'$ smaller than $N({B}')$. 
Then, $\pi_{B'}|_{X\setminus\Int N'({B}')}$ is a surjective submersion.
Indeed, it is a submersion because $f(C_f)$ is transverse to each page, and the surjectivity holds by the definition of $\pi_B$ and $f$. 
Since $X\setminus\Int N'({B}')$ is compact, by Ehresmann's fibration theorem, $\pi_{B'}|_{X\setminus\Int N'({B}')}$ is a fiber bundle. 
Therefore, we also conclude that $\pi_{B'}$ is a fiber bundle. 
Consequently, $f$ induces the open book on $X$ as above. 
Furthermore, it follows from the definition of the open book on $X$ that the restriction of $f$ to each page is a Lefschetz fibration with $C_f\cap Y$ as the critical point set. 
\end{proof}

By \Cref{Lemma3.9}, $f$ induces an open book on $X$. 
Since $f$ is an allowable genus-$1$ Lefschetz fibration, each page $Y=f^{-1}(N)$ admits an allowable genus-$1$ Lefschetz fibration $g\colon Y\to N\cong D^2$ obtained by restricting $f$ to $Y$. 
We verify that $Y$ is spin. 
Define $q\colon H_1(T^2;\mathbb{Z}_2)\to\mathbb{Z}_2$ by $q(0)=0$ and $q(x)=1$ for any $x\neq 0$. 
Since $H_1(T^2;\mathbb{Z}_2)\cong\mathbb{Z}_2\oplus\mathbb{Z}_2$, we may verify that $q$ is a quadratic function. 
Fix a Hurwitz system and identify a regular fiber with $T^2$. 
Let $c$ be any vanishing cycle of $g$ for the Hurwitz system. 
Since $g$ is allowable, $[c]\neq 0$ in $H_1(T^2;\mathbb{Z})$. 
Thus, $c$ represents a primitive element in $H_1(T^2;\mathbb{Z})$ by \cite[Proposition~6.2]{FM}, and hence $[c]\neq 0$ in $H_1(T^2;\mathbb{Z}_2)$. 
Hence, $q([c])=1\neq 0$. 
Therefore, by \cite{Sti}, $Y$ is spin. 
By the open book on $X$, we have $j^* w_2(X)=w_2(Y)$ and $j^*$ is injective, where $j$ is the inclusion. 
Therefore, $w_2(X)=0$, and hence $X$ is spin. 
\end{proof}

\begin{rem}
The construction in \Cref{Lemma3.9} also applies when the target manifold is an arbitrary $3$-manifold. 
Let $f\colon X\to M$ be a Lefschetz fibration, where $X$ is a closed, connected, oriented $5$-manifold and $M$ is a closed, connected, oriented $3$-manifold equipped with a fixed open book. 
By Skora's generalization of Alexander's theorem~\cite{Sko}, there is an ambient isotopy $h_t$ of $M$ such that the critical value set $h_1(f(C_f))$ is disjoint from the binding and intersects with each page transversely and positively. 
We denote the resulting Lefschetz fibration $h_1\circ f$ by $f$. 
The same argument as in the proof of~\Cref{Lemma3.9} shows that $f$ induces an open book on $X$. 
Moreover, the restriction of $f$ to each page of $X$ is a Lefschetz fibration over the corresponding page of $M$.
\end{rem}

\section{Further remarks}

In this section, we discuss the fundamental groups of the source manifolds of Lefschetz fibrations and the existence of sections.

\subsection{Remarks on fundamental groups}
In \Cref{Thm1.1}, we mainly focus on Lefschetz fibrations on simply connected $5$-manifolds.
In this subsection, we show that every finitely presented group is realized as the fundamental group of a closed, oriented $5$-manifold that admits a Lefschetz fibration to $S^3$.

\begin{prop}
Let $G$ be a finitely presented group. 
Then, there exists a closed, oriented $5$-manifold $X$ with $\pi_1(X)\cong G$ that admits a Lefschetz fibration to $S^3$. 
\end{prop}

\begin{proof}
Such a Lefschetz fibration is constructed as follows. 
By \cite{Kor}, there exists a Lefschetz fibration $g\colon Y\to S^2$, where $Y$ is a closed, oriented $4$-manifold such that $\pi_1(Y)\cong G$. 
Moreover, this Lefschetz fibration has a section $s\colon S^2\to Y$.
We take a sufficiently small open disk $D\subset S^2$ centered at a regular value of $g$ and set $Y'=Y\setminus g^{-1}(D)$. 
Then, we obtain the Lefschetz fibration $g'=g|_{Y'}\colon Y'\to S^2\setminus D\cong D^2$. 
Since $s(\partial (S^2\setminus D))$ bounds the disk $s(S^2\setminus D)$ in $Y'$, we obtain $\pi_1(Y')\cong \pi_1(Y)\cong G$.
As in \Cref{Example2.3}, we construct a Lefschetz fibration $f\colon X\to S^3$ from $g'$ and the identity maps of $Y'$ and $D^2$. 
Then, van Kampen's theorem implies that $\pi_1(X)\cong\pi_1(Y')\cong G$. 
\end{proof}

\subsection{Remarks on sections}
Let $f\colon X\to M$ be a Lefschetz fibration, where $X$ is a closed, oriented $5$-manifold and $M$ is a closed, oriented $3$-manifold.
A smooth map $s\colon M\to X$ is called a \emph{section} of $f$ if $f\circ s=\id_M$.
The following proposition gives a necessary condition for the existence of a section.

\begin{prop}\label{prop3.13}
Let $f\colon X\to M$ be a Lefschetz fibration.
If $f$ admits a section, then $b_3(X)\geq 1$.
In particular, $H_2(X;\mathbb{Z})$ cannot be a finite group.
\end{prop}

\begin{proof}
Let $s\colon M\to X$ be a section of $f$.
Since $f_*\circ s_*=\id$, the homomorphism $f_*$ is surjective, and the short exact sequence
$$
0\to \ker f_*\to H_3(X;\mathbb{Z})
\xrightarrow{f_*} H_3(M;\mathbb{Z})\to 0
$$
splits.
Hence, we have $H_3(X;\mathbb{Z})\cong H_3(M;\mathbb{Z})\oplus\ker f_*$, which implies that $b_3(X)\geq 1$.
By Poincar\'e duality, we have $b_2(X)=b_3(X)\geq 1$.
Therefore, $H_2(X;\mathbb{Z})$ cannot be a finite group.
\end{proof}

Combining \Cref{prop3.13} with \Cref{Thm1.1}, we obtain infinitely many examples of Lefschetz fibrations from closed, oriented, simply connected $5$-manifolds to $S^3$ that admit no section.
In particular, no Lefschetz fibration from a homology $5$-sphere to $S^3$ admits a section.

\end{document}